\documentclass[11pt,twoside,reqno]{amsart}
\usepackage{amsmath,amssymb,amsthm,mathtools}
\usepackage{xcolor}
\usepackage[noadjust]{cite}
\usepackage{indentfirst}
\usepackage{microtype}
\allowdisplaybreaks[4]
\numberwithin{equation}{section}
\newcommand{\R}{\mathbb R}
\newcommand{\Div}{\operatorname{div}}
\newcommand{\Dcal}{\mathcal D}
\newcommand{\Gcal}{\mathcal G}
\newcommand{\cO}{\mathcal O}
\newcommand{\cS}{\mathcal S}
\newcommand{\cT}{\mathcal T}
\newtheorem{theorem}{Theorem}[section]
\newtheorem{lemma}[theorem]{Lemma}
\newtheorem{proposition}[theorem]{Proposition}
\newtheorem{corollary}[theorem]{Corollary}

\title[A Sharp Hardy Inequality for the Curl Operator]{A Sharp Hardy Inequality for the Curl Operator}
\author[J. Mederski]{Jarosław Mederski}
\thanks{J.~Mederski (corresponding author), Institute of Mathematics of the Polish Academy of Sciences,
	ul.~Śniadeckich 8, 00-656 Warsaw, Poland, and Faculty of Mathematics and Computer Science,
	Nicolaus Copernicus University in Toruń, ul.~Chopina 12/18, 87-100 Toruń, Poland.
	\href{mailto:jmederski@impan.pl}{jmederski@impan.pl}.
	ORCID \href{https://orcid.org/0000-0002-7800-8200}{0000-0002-7800-8200}}
\author[R. Qi]{Ruiyu Qi}
\thanks{R.~Qi, School of Mathematics and Statistics, Northwestern Polytechnical University,
	Xi'an, Shaanxi 710129, China. \href{mailto:qiry@mail.nwpu.edu.cn}{qiry@mail.nwpu.edu.cn}}
\date{}
\usepackage[colorlinks=true,hypertexnames=false,
linkcolor=blue,anchorcolor=black,citecolor=blue,urlcolor=black,
linktocpage,pdfpagelabels,bookmarksnumbered,bookmarksopen]{hyperref}
\usepackage[hyperpageref]{backref}
\hypersetup{pdfauthor={Jarosław Mederski and Ruiyu Qi},
	pdftitle={A Sharp Hardy Inequality for the Curl Operator},
	pdfsubject={Sharp Hardy and Hardy-Leray inequalities for vector fields},
	pdfkeywords={Hardy inequality, curl operator, sharp constant, Hardy-Leray inequality, solenoidal fields, Navier-Stokes equations}}

\begin{document}
	\begin{abstract}
		We prove a sharp Hardy inequality for the curl operator in $\R^3$,
		\[
		\int_{\R^3}|\nabla\times u|^2\,dx
		\geq\frac{9}{4}\inf_{\psi\in\mathcal C_c^\infty(\R^3)}
		\int_{\R^3}\frac{|u+\nabla\psi|^2}{|x|^2}\,dx,
		\]
		for every smooth compactly supported vector field $u$, with no
		condition on its divergence. Equality holds if and only if $u$ is curl-free.
		For solenoidal fields, we show that the infimum on the right-hand side is bounded
		below by $25/153$ times $\int_{\R^3}|u|^2|x|^{-2}\,dx$. This constant is
		sharp, and the inequality is strict for $u\ne0$. As a consequence, we obtain
		a positive distance remainder term in the Hardy--Leray inequality with the sharp
		constant $25/68$. We also
		determine all pairs of nonnegative coefficients for which this remainder and radial remainder
		$\int_{\R^3}\bigl|\partial_ru+\frac{u}{2|x|}\bigr|^2\,dx$, can be retained simultaneously. When the radial
		remainder is retained in full, the largest possible coefficient of the
		distance remainder is $9/26$. For perturbations of a Landau flow, we give
		an explicit condition under which the energy inequality retains both
		remainders. Finally, the
		constant $9/4$ remains sharp under axial symmetry, and also in the
		classes of axisymmetric poloidal and toroidal fields.
	\end{abstract}
	\maketitle
	
	\section{Introduction}\label{sec:intro}
	
	The classical Hardy inequality in $\R^3$ states that
	\begin{equation}\label{eq:classical}
		\int_{\R^3}|\nabla f|^2\,dx
		\geq\frac{1}{4}\int_{\R^3}\frac{|f|^2}{|x|^2}\,dx,
		\qquad f\in\mathcal C_c^\infty(\R^3),
	\end{equation}
	and the constant $\frac{1}{4}$ is optimal. The one-dimensional inequality
	goes back to Hardy \cite{Hardy1925}, and \eqref{eq:classical} was used
	by Leray \cite{Leray1934} in his work on the Navier--Stokes equations.
	We refer to \cite{BalinskyEvansLewis2015} for more information on Hardy
	inequalities. Applying \eqref{eq:classical} to each component, we get
	the same inequality for vector fields
	$u\in\mathcal C_c^\infty(\R^3;\R^3)$.
	
	If the vector field is in addition divergence-free, then the constant
	$\frac{1}{4}$ can be improved. Costin and Maz'ya \cite{CostinMazya2008}
	proved that
	\begin{equation}\label{eq:HL}
		\int_{\R^3}|\nabla u|^2\,dx
		\geq\frac{25}{68}\int_{\R^3}\frac{|u|^2}{|x|^2}\,dx
	\end{equation}
	for all axisymmetric fields $u\in\mathcal C_c^\infty(\R^3;\R^3)$
	with $\Div u=0$, and that the constant $\frac{25}{68}$ is optimal.
	Here and in the sequel, a field $u$ is called \emph{solenoidal} if
	$\Div u=0$, and \emph{axisymmetric} about the
	$x_3$-axis if $u(Qx)=Qu(x)$ for every rotation $Q$ about that axis.
	Hamamoto \cite{Hamamoto2020} removed the assumption of axial symmetry,
	and later obtained the corresponding sharp inequality in every
	dimension $N\geq3$ \cite{Hamamoto2024}.
	We refer to \eqref{eq:HL} as the Hardy--Leray inequality for solenoidal
	fields.
	For {\em toroidal} fields, that is,
	fields satisfying $\Div u=0$ and $x\cdot u=0$, the sharp
	constant in $\R^3$ is $\frac{9}{4}$; see \cite[Section~4.4]{Hamamoto2024}.
	For curl-free fields, Hamamoto and Takahashi determined the sharp
	constant in the Hardy--Leray inequality and obtained a remainder term
	\cite{HamamotoTakahashiMA,HamamotoTakahashiJFA}.
	
	It is natural to ask whether a Hardy inequality holds if the gradient $\nabla u$ is replaced by $\nabla\times u$ and no condition on the divergence is imposed.
	The main difficulty is that the curl operator has an infinite-dimensional kernel. Indeed,
	$\nabla\times(\nabla\psi)=0$ for every
	$\psi\in\mathcal C_c^\infty(\R^3)$, and hence
	$\int_{\R^3}|\nabla\times u|^2\,dx$ cannot control
	$\int_{\R^3}\frac{|u|^2}{|x|^2}\,dx$ for all $u$.
	A similar difficulty arises in the Sobolev-type inequality for the
	curl operator obtained by the first author and Szulkin
	\cite{MederskiSzulkin2021}, where the $L^6$-norm of $u$ is replaced by
	the $L^6$-distance from $u$ to the curl-free fields, and the best
	constant is attained. In the same spirit, we replace the weighted norm
	of $u$ by
	its weighted distance
	to the gradient fields.
	
	More precisely, let
	\begin{equation}\label{eq:D}
		H\coloneqq L^2(\R^3,|x|^{-2}\,dx;\R^3)
	\end{equation}
	be the weighted space equipped with the inner product
	$\langle u,v\rangle_H\coloneqq
	\int_{\R^3}u\cdot v\,|x|^{-2}\,dx$
	and the corresponding norm $\|\cdot\|_H$. Let $\Gcal$ be the closure in $H$ of the set
	of gradients $\nabla\psi$ with $\psi\in\mathcal C_c^\infty(\R^3)$.
	For $u\in H$, we denote by
	\[
	\Dcal(u)\coloneqq\inf_{g\in\Gcal}\|u-g\|_H^2
	=\inf_{\psi\in\mathcal C_c^\infty(\R^3)}
	\int_{\R^3}\frac{|u+\nabla\psi|^2}{|x|^2}\,dx
	\]
	the squared distance from $u$ to $\Gcal$ in $H$.
	Moreover, let $H_{\mathrm{curl}}$ be the space of all fields
	$v\in H$ with $\nabla\times v\in L^2(\R^3;\R^3)$, where the curl is understood
	in the sense of distributions, equipped with the norm
	\[
	\|v\|_{H_{\mathrm{curl}}}^2\coloneqq
	\int_{\R^3}\frac{|v|^2}{|x|^2}\,dx
	+\int_{\R^3}|\nabla\times v|^2\,dx.
	\]
	Our first result reads as follows.
	
	\begin{theorem}\label{thm:main}
		For every $u\in H_{\mathrm{curl}}$, we have
		\begin{equation}\label{eq:main}
			\int_{\R^3}|\nabla\times u|^2\,dx
			\geq\frac{9}{4}\,\Dcal(u).
		\end{equation}
		Equality holds in \eqref{eq:main} if and only if $\nabla\times u=0$.
		Equivalently, for every
		$v\in H_{\mathrm{curl}}$, we have
		\begin{equation}\label{eq:main-v}
			\int_{\R^3}|\nabla\times v|^2\,dx
			\geq\frac{9}{4}\int_{\R^3}\frac{|v|^2}{|x|^2}\,dx
			\qquad\text{whenever}\qquad
			\Div\left(\frac{v}{|x|^2}\right)=0
		\end{equation}
		in the sense of distributions. Equality holds in \eqref{eq:main-v}
		if and only if $v=0$. The constant $\frac{9}{4}$ is optimal in both
		inequalities.
	\end{theorem}
	
	Proposition~\ref{prop:projection} below identifies the fields satisfying the constraint in
	\eqref{eq:main-v} with the orthogonal complement $\Gcal^\perp$ of $\Gcal$ in $H$.
	The orthogonal projection $v=P_{\Gcal^\perp}u$ of $u$ onto $\Gcal^\perp$
	preserves the curl and satisfies $\|v\|_H^2=\Dcal(u)$, so \eqref{eq:main}
	and \eqref{eq:main-v} are equivalent.
	
	For $v\in H_{\mathrm{curl}}$,
	by the product rule for distributions we have
	\begin{equation}\label{eq:div-identity}
		\Div\left(\frac{v}{|x|^2}\right)
		=\frac{1}{|x|^2}\left(\Div v-\frac{2\,x\cdot v}{|x|^2}\right)
		\qquad\text{in }\R^3\setminus\{0\}.
	\end{equation}
	Thus a solenoidal field satisfying the weighted constraint in \eqref{eq:main-v}
	must be tangent to the spheres centered at the origin, that is, $x\cdot v(x)=0$
	almost everywhere. Toroidal test fields satisfy both divergence conditions on $\R^3$.
	Since $\|\nabla v\|_2=\|\nabla\times v\|_2$ for such $v$, Hamamoto's
	Hardy--Leray estimate for toroidal fields \cite[Section~4.4]{Hamamoto2024}
	yields \eqref{eq:main-v} on this class with the sharp constant $\frac{9}{4}$.
	Theorem~\ref{thm:main} considerably extends this estimate, with the same sharp constant, to every
	$v\in H_{\mathrm{curl}}$ satisfying $\Div(v/|x|^2)=0$, or equivalently,
	$\Dcal(v)=\|v\|_H^2$. The weighted constraint also admits fields that are
	not everywhere tangent to the spheres centered at the origin; see  Section~\ref{sec:symmetry}.
	
	If $u\in H_{\mathrm{curl}}$ is solenoidal, then
	$\|\nabla u\|_2=\|\nabla\times u\|_2$, as we shall see in
	Lemma~\ref{lem:div-curl}. Therefore, in order to deduce
	\eqref{eq:HL} from \eqref{eq:main}, it is enough to estimate $\Dcal(u)$
	from below in terms of $\|u\|_H^2$.
	
	\begin{theorem}\label{prop:comparison}
		Let $u\in H$ satisfy $\Div u=0$ in the sense of distributions. Then
		\begin{equation}\label{eq:distance-comparison}
			\frac{25}{153}\|u\|_H^2\leq\Dcal(u)\leq\|u\|_H^2.
		\end{equation}
		Both constants are optimal. The first inequality is strict if
		$u\ne0$, and equality holds in the second inequality if
		and only if $u$ is toroidal.
	\end{theorem}
	
	Combining \eqref{eq:main} with the lower bound in \eqref{eq:distance-comparison}, we obtain a new proof of the Hardy--Leray inequality \eqref{eq:HL} for every
	solenoidal $u\in H_{\mathrm{curl}}$, without a symmetry assumption. The sharp
	constant is the product $\frac{9}{4}\cdot\frac{25}{153}=\frac{25}{68}$.
	
	To compare the remainder arising from the distance to gradients with
	Hamamoto's radial remainder, we write $r=|x|$ and $\partial_r=(x/r)\cdot\nabla$, and we set
	\[
	R_{\mathrm{rad}}(u)=\left\|\partial_r u+\frac{u}{2r}\right\|_2^2,
	\qquad R_{\mathrm{dist}}(u)=\frac{9}{4}
	\left(\Dcal(u)-\frac{25}{153}\|u\|_H^2\right).
	\]
	Hamamoto obtained the radial remainder by estimating the poloidal and toroidal
	components separately \cite[Sections~4.3--4.4]{Hamamoto2024}. By orthogonality,
	adding the two estimates we obtain \eqref{eq:HL} with $R_{\mathrm{rad}}(u)$
	on the right-hand side for solenoidal fields
	$u\in\mathcal C_c^\infty(\R^3\setminus\{0\};\R^3)$; by Theorem~\ref{thm:joint} below with
	$(\alpha,\beta)=(1,0)$, the same is true for every solenoidal $u\in H_{\mathrm{curl}}$. Our
	inequality \eqref{eq:main} gives \eqref{eq:HL} with $R_{\mathrm{dist}}(u)$,
	which is positive for $u\ne0$ by the strict lower bound in \eqref{eq:distance-comparison}.
	We now determine all pairs of nonnegative coefficients for which both
	remainders can be retained simultaneously in \eqref{eq:HL}.
	
	\begin{theorem}\label{thm:joint}
		Let $\alpha,\beta\ge0$. The inequality
		\begin{equation}\label{eq:joint}
			\|\nabla u\|_2^2\geq\frac{25}{68}\|u\|_H^2
			+\alpha R_{\mathrm{rad}}(u)+\beta R_{\mathrm{dist}}(u)
		\end{equation}
		holds for every solenoidal $u\in H_{\mathrm{curl}}$ if and only if
		$(\alpha,\beta)$ belongs to the closed polygon with vertices
		\[
		(0,0),\quad (1,0),\quad \left(1,\frac{9}{26}\right),\quad
		\left(\frac{25}{153},1\right),\quad (0,1).
		\]
		The set of such pairs $(\alpha,\beta)$ does not change if
		\eqref{eq:joint} is required only for smooth compactly supported
		solenoidal fields.
	\end{theorem}
	
	In particular, if the radial remainder is taken with coefficient $1$,
	then the largest admissible coefficient of the distance remainder is
	$\frac{9}{26}$, and if the distance remainder is taken with coefficient
	$1$, then the largest admissible coefficient of the radial one is
	$\frac{25}{153}$. The segment joining these two vertices is determined by
	poloidal fields built on spherical
	harmonics of degree one; see Section~\ref{sec:joint} for the
	decomposition into the poloidal and toroidal parts.
	If, in addition, the
	spherical harmonic is axisymmetric, then we infer that the constant
	$\frac{9}{4}$ in \eqref{eq:main} is sharp even in the class of
	solenoidal axisymmetric poloidal test fields; see
	Corollary~\ref{cor:symmetry}, where three symmetry classes are
	considered.
	
	Let us sketch the proof of Theorem~\ref{thm:main}. It proceeds in three
	steps and does not require an expansion in spherical harmonics.
	First, we take $v=P_{\Gcal^\perp}u$, so that
	$\Dcal(u)=\|v\|_H^2$, $\nabla\times v=\nabla\times u$,
	and $h=\frac{v}{|x|^2}$ is solenoidal. Second, we seek a vector potential
	$A$ satisfying $\nabla\times A=h$. In Fourier variables, with the Fourier transform denoted by a hat, this equation reads
	$i\xi\times\widehat A=\widehat h$. Since $\Div h=0$ implies
	$\xi\cdot\widehat h=0$, we can solve it by setting
	$\widehat A(\xi)=\frac{i\xi\times\widehat h(\xi)}{|\xi|^2}$ for $\xi\ne0$.
	Applying Lemma~\ref{lem:transverse} to $\widehat h$ and using Plancherel's
	theorem, we obtain
	\[
	\|A\|_2=\left\|\frac{\widehat h}{|\xi|}\right\|_2
	\leq\frac{2}{3}\|\nabla_\xi\widehat h\|_2
	=\frac{2}{3}\||x|h\|_2=\frac{2}{3}\|v\|_H .
	\]
	Third, integration by parts shows that
	$\|v\|_H^2=\int_{\R^3}(\nabla\times u)\cdot A\,dx$, and the
	Cauchy--Schwarz inequality implies \eqref{eq:main}.
	
	In the proof of Theorem~\ref{prop:comparison}, the condition $\Div u=0$
	allows us to subtract the spherical mean of a test function $\phi$ in $\langle u,\nabla\phi\rangle_H$.
	This removes the degree-zero harmonic \cite[Theorem~2.19]{KirschHettlich2015}.
	A scalar Hardy inequality then yields the lower bound in \eqref{eq:distance-comparison},
	and its remainder term excludes equality for $u\ne0$.
	
	Sections~\ref{sec:hardy} and~\ref{sec:comparison} prove the curl inequality
	and the sharp distance comparison for solenoidal fields, respectively.
	Sections~\ref{sec:joint} and~\ref{sec:sharpness} determine the admissible
	remainder coefficients and the sharp constants under axial symmetry,
	and Section~\ref{sec:fluids} applies the estimates to perturbations of a Landau flow.
	
	\medskip
	\noindent\textbf{Notation.}
	For an open set $\Omega$, $\mathcal C_c^\infty(\Omega)$ denotes the
	space of smooth functions with compact support in $\Omega$. All functions and vector fields are real-valued unless otherwise stated.
	We write $\nabla F$ for the Jacobian matrix of a vector field $F$,
	that is, $(\nabla F)_{ij}=\partial_jF_i$. The norm in $L^p(\R^3)$ is
	denoted by $\|\cdot\|_p$ for $1\le p\le\infty$, and $B_R=\{x\in\R^3:|x|<R\}$.
	We denote by $\mathbb S^2$ the unit sphere in $\R^3$ and by
	$d\omega$ the surface measure on $\mathbb S^2$. For $x\ne0$,
	we write $x=r\omega$ with $r=|x|$ and $\omega\in\mathbb S^2$.
	The radial unit vector field is $n(x)=\frac{x}{|x|}$, so $n(r\omega)=\omega$.
	Derivatives of nonsmooth functions are understood in the sense of
	distributions.
	A field $u$ is \emph{curl-free} if $\nabla\times u=0$.
	Fields in $\mathcal C_c^\infty(\R^3;\R^3)$ are called \emph{test fields}.
	We denote by $e_1,e_2,e_3$ the standard basis of $\R^3$. By $C$ we denote positive constants which may change from line to line; a subscript, as in $C_c$ or $C_T$, indicates the dependence on a parameter.
	
	\section{The sharp Hardy inequality for the curl operator}\label{sec:hardy}
	
	\subsection{The weighted projection}\label{sec:projection}
	
	Let $P_{\Gcal}$ and $P_{\Gcal^\perp}$ be the orthogonal projections
	onto $\Gcal$ and $\Gcal^\perp$
	in the weighted space $H$ defined in \eqref{eq:D}.
	
	\begin{proposition}\label{prop:projection}
		A field $v\in H$ belongs to $\Gcal^\perp$ if and only if
		$\Div\bigl(\frac{v}{r^2}\bigr)=0$ in the sense of distributions. For every $u\in H$,
		its projection $v=P_{\Gcal^\perp}u$ satisfies
		\[
		\Dcal(u)=\|v\|_H^2,\qquad \nabla\times v=\nabla\times u.
		\]
	\end{proposition}
	
	\begin{proof}
		Since $v/r\in L^2$ and $1/r\in L^2_{\mathrm{loc}}$, the field
		$v/r^2$ is locally integrable.
		For each $\psi\in\mathcal C_c^\infty(\R^3)$ we have
		$\langle\Div(v/r^2),\psi\rangle=-\langle v,\nabla\psi\rangle_H$, and
		hence $\Div(v/r^2)=0$ if and only if $v\in\Gcal^\perp$. Now let $u\in H$
		and $v=P_{\Gcal^\perp}u$. Then $u-v=P_{\Gcal}u$, and so
		$\Dcal(u)=\|v\|_H^2$. Moreover, $u-v$ is the limit in $H$ of a sequence
		of test gradients, and this sequence converges also in
		$L^2_{\mathrm{loc}}$, because $\|w\|_{L^2(B_R)}\le R\|w\|_H$ for
		$w\in H$. Therefore $\nabla\times(u-v)=0$ in the sense of distributions.
	\end{proof}
	
	\begin{lemma}\label{lem:approximation}
		Let $w:\R^3\to\mathbb C^3$ satisfy $\frac{w}{r}\in L^2$, and let $D$ denote either
		$\nabla$ or $\nabla\times$. If $Dw\in L^2$, then there exist
		$w_k\in\mathcal C_c^\infty(\R^3\setminus\{0\};\mathbb C^3)$ with
		\[
		\left\|\frac{w_k-w}{r}\right\|_2+\|Dw_k-Dw\|_2\longrightarrow0
		\qquad\text{as }k\to\infty.
		\]
		The approximants may be chosen real when $w$ is real.
	\end{lemma}
	
	\begin{proof}
		Let $\eta\in\mathcal C_c^\infty(\R)$ be a real function equal to one
		in a neighborhood of zero, and let $\eta_k(x)=\eta(k^{-1}\log r)$ for
		$x\ne0$ and $\eta_k(0)=0$. Then each $\eta_k$ is smooth and supported
		in an annulus, and $\eta_k\to1$ almost everywhere.
		The logarithmic variable ensures that
		$|\nabla\eta_k|\,|w|\leq\frac{C}{k}\,\frac{|w|}{r}$, and the right-hand side is controlled by the assumption $\frac{w}{r}\in L^2$. Indeed,
		\[
		\nabla\eta_k(x)=\frac{\eta'(k^{-1}\log r)}{kr}\,n,
		\qquad n=\frac{x}{r}.
		\]
		By dominated convergence, $\frac{\eta_kw-w}{r}\to0$ in $L^2$.
		For the curl, the product rule reads
		$\nabla\times(\eta_kw)=\eta_k\nabla\times w+\nabla\eta_k\times w$,
		and for the gradient the additional term is estimated in the same
		way. Thus in both cases
		\[
		\|D(\eta_kw)-Dw\|_2
		\leq\|(\eta_k-1)Dw\|_2+k^{-1}\|\eta'\|_\infty\left\|\frac{w}{r}\right\|_2\to0.
		\]
		Let $\Phi\in\mathcal C_c^\infty(B_1)$ be a real standard mollifier and
		set $\Phi_\delta(x)=\delta^{-3}\Phi(x/\delta)$. For each $k$, let
		$a_k=\operatorname{dist}(0,\operatorname{supp}\eta_k)>0$ and set
		\[
		w_k=\Phi_{\delta_k}*(\eta_k w),\qquad 0<\delta_k<a_k/2.
		\]
		Then $w_k$ is smooth, compactly supported and vanishes on $B_{a_k/2}$.
		For fixed $k$, mollification converges in $L^2$ and commutes with $D$.
		Since $r^{-1}\le 2/a_k$ on the supports of both fields, we can choose
		$\delta_k$ so small that
		\[
		\left\|\frac{w_k-\eta_k w}{r}\right\|_2
		+\|Dw_k-D(\eta_k w)\|_2<\frac{1}{k}.
		\]
		Together with the convergence of $\eta_k w$ established above, this proves the lemma.
	\end{proof}
	
	\subsection{A Hardy inequality for transverse fields}\label{sec:transverse}
	
	If $x\cdot F=0$, then $F$
	is tangent to the spheres centered at the origin. We first show that
	the derivatives of $F$ in the two tangential directions
	contribute at least $2\left\|\frac{F}{r}\right\|_2^2$ to $\|\nabla F\|_2^2$.
	The remaining $\frac{1}{4}\left\|\frac{F}{r}\right\|_2^2$ is obtained
	by completing the square in the radial derivative.
	For toroidal fields, the resulting estimate follows from
	\cite[Section~4.4]{Hamamoto2024}.
	
	\begin{lemma}\label{lem:transverse}
		Let $F$ be a vector-valued distribution on $\R^3$, with real or complex
		components, such that $\nabla F\in L^2$ and $x\cdot F=0$ in the sense
		of distributions.
		Then $F$ is represented by a function with $F/r\in L^2$, and
		\begin{equation}\label{eq:transverse}
			\|\nabla F\|_2^2\geq\frac{9}{4}\left\|\frac{F}{r}\right\|_2^2+
			\left\|\partial_rF+\frac{F}{2r}\right\|_2^2.
		\end{equation}
		In particular, $\|\nabla F\|_2^2>\frac{9}{4}\left\|\frac{F}{r}\right\|_2^2$ if $F\ne0$.
	\end{lemma}
	
	\begin{proof}
		Differentiating $x\cdot F=0$ in the sense of distributions, we get
		$F_i=-\sum_{j=1}^3 x_j\partial_iF_j$. The right-hand side belongs to
		$L^2_{\mathrm{loc}}$, so $F$ is represented by a function. By the
		Cauchy--Schwarz inequality, $|F|^2\le r^2|\nabla F|^2$ almost
		everywhere, and hence $F/r\in L^2$.
		
		We first prove \eqref{eq:transverse} for a real smooth field supported in an annulus.
		Fix $x\ne0$ and choose Cartesian coordinates in which $x=(0,0,r)$.
		At this point $F_3=0$ and $\partial_rF=\partial_3F$.
		Differentiating $x\cdot F=0$ with respect to $x_j$, we find
		$F_j+x\cdot\partial_jF=0$, so $\partial_jF_3=-\frac{F_j}{r}$ for
		$j=1,2,3$. In other words, the constraint determines the third row
		of the matrix $\nabla F$ at this point. With
		$p=(F_1,F_2)^{\mathsf T}$ and $d=(\partial_3F_1,\partial_3F_2)^{\mathsf T}$, we have
		\[
		M=\nabla F=
		\begin{pmatrix}B&d\\-\frac{p^{\mathsf T}}{r}&0\end{pmatrix},\qquad
		B=(\partial_jF_i)_{1\leq i,j\leq2}.
		\]
		Summing the squares of the entries, we have
		$|M|^2=|\partial_rF|^2+\frac{|F|^2}{r^2}+|B|^2$,
		where $|\cdot|$ denotes the Frobenius norm of a matrix.
		We now show that, after integration, the last term
		is also bounded below by $\left\|\frac{F}{r}\right\|_2^2$. Indeed, for $B=(b_{ij})$,
		\[
		|B|^2-2\det B=(b_{11}-b_{22})^2+(b_{12}+b_{21})^2\geq0.
		\]
		To integrate the determinant, we note that
		$\Div F=\operatorname{tr}B$ and
		$\operatorname{tr}(M^2)=\operatorname{tr}(B^2)-\frac{2p\cdot d}{r}$.
		Since $(\operatorname{tr}B)^2-\operatorname{tr}(B^2)=2\det B$
		and $p\cdot d=F\cdot\partial_rF$, it follows that
		\[
		2\det B=(\Div F)^2-\operatorname{tr}(M^2)
		-\frac{2}{r}F\cdot\partial_rF.
		\]
		The right-hand side does not depend on the choice of coordinates.
		The integrals of its first two terms coincide, since integration by
		parts gives
		\[
		\int_{\R^3}\operatorname{tr}(M^2)\,dx
		=\sum_{i,j}\int_{\R^3}\partial_jF_i\,\partial_iF_j\,dx
		=-\int_{\R^3}F\cdot\nabla(\Div F)\,dx
		=\int_{\R^3}(\Div F)^2\,dx.
		\]
		For the last term we use $\Div\bigl(\frac{x}{r^2}\bigr)=\frac{1}{r^2}$ to obtain
		\[
		-2\int_{\R^3}\frac{F\cdot\partial_rF}{r}\,dx
		=-\int_{\R^3}\frac{x}{r^2}\cdot\nabla |F|^2\,dx
		=\left\|\frac{F}{r}\right\|_2^2.
		\]
		Thus $\int_{\R^3}|B|^2\,dx\geq\int_{\R^3}2\det B\,dx=\left\|\frac{F}{r}\right\|_2^2$.
		Substituting this into the formula for $|M|^2$, we arrive at
		\[
		\|\nabla F\|_2^2\geq\|\partial_rF\|_2^2+2\left\|\frac{F}{r}\right\|_2^2.
		\]
		By the same integration by parts in the radial variable,
		$\left\|\partial_rF+\frac{F}{2r}\right\|_2^2=\|\partial_rF\|_2^2-\frac{1}{4}\left\|\frac{F}{r}\right\|_2^2$,
		and \eqref{eq:transverse} follows for smooth real fields.
		The complex case follows by applying the estimate to the real and imaginary parts.
		
		For general $F$, let $w_k$ be the smooth approximants
		of $F$ given by Lemma~\ref{lem:approximation} with
		$D=\nabla$, and let $F_k=w_k-(n\cdot w_k)\,n$ be their
		tangential parts. These fields are smooth, compactly supported in
		$\R^3\setminus\{0\}$, and $x\cdot F_k=0$.
		Since $n\cdot F=0$, we have
		$F_k-F=(w_k-F)-\bigl(n\cdot(w_k-F)\bigr)n$, and the bounds $|n|=1$ and
		$|\nabla n|\leq\frac{C}{r}$ give
		\[
		\left\|\frac{F_k-F}{r}\right\|_2+\|\nabla(F_k-F)\|_2
		\leq C\Bigl(\left\|\frac{w_k-F}{r}\right\|_2+\|\nabla(w_k-F)\|_2\Bigr)\to0.
		\]
		In particular, $\partial_rF_k\to\partial_rF$ in $L^2$, and so we can
		pass to the limit in every term of \eqref{eq:transverse}.
		
		Suppose now that
		$\|\nabla F\|_2^2=\frac{9}{4}\left\|\frac{F}{r}\right\|_2^2$. Then the
		last term in \eqref{eq:transverse} vanishes, that is,
		$\partial_rF+\frac{F}{2r}=0$ almost everywhere. Since $F\in H^1$ on
		every annulus centered at the origin, in polar
		coordinates $F$ has a representative which is locally absolutely
		continuous on almost every ray; this follows from the absolute
		continuity of Sobolev functions on lines and from Fubini's theorem.
		Hence the derivative of $r\mapsto r^{\frac{1}{2}}F(r\omega)$ vanishes
		for almost every $\omega$, and so $F(r\omega)=r^{-\frac{1}{2}}G(\omega)$.
		If $G$ were nonzero on a set of positive surface measure, then
		$\left\|\frac{F}{r}\right\|_2^2$ would be infinite, because the radial
		integral is $\int_0^\infty\frac{dr}{r}$. Therefore $F=0$.
	\end{proof}
	
	\subsection{The vector potential and the curl estimate}\label{subsec:potential}
	
	For solenoidal $h$, the identity $\xi\cdot\widehat h=0$ allows us to estimate
	$\widehat h/|\xi|$ by Lemma~\ref{lem:transverse} and hence to construct an $L^2$
	vector potential. We use the unitary Fourier transform with $\widehat{\partial_jh}=i\xi_j\widehat h$.
	
	\begin{lemma}\label{lem:potential}
		Suppose $h:\R^3\to\R^3$ satisfies $rh\in L^2(\R^3;\R^3)$ and
		$\Div h=0$ in the sense of distributions. Then there is a unique solenoidal
		$A\in L^2(\R^3;\R^3)$ with $\nabla\times A=h$. It satisfies
		$\|A\|_2\leq\frac{2}{3}\|rh\|_2$, with strict inequality for $h\ne0$.
	\end{lemma}
	
	\begin{proof}
		The bound $|\langle h,Z\rangle|\leq\|rh\|_2\left\|\frac{Z}{r}\right\|_2$
		shows that $h$ is a tempered distribution. Indeed, for a Schwartz test field $Z$,
		splitting the integral at $r=1$ gives
		$\left\|\frac{Z}{r}\right\|_2^2\leq4\pi\|Z\|_\infty^2+\|Z\|_2^2$.
		Let $F=\widehat h$. Since each $x_jh$ belongs to $L^2$,
		the identity $\partial_{\xi_j}F=-i\widehat{x_jh}$ and Plancherel's
		theorem give
		\[
		\|\nabla_\xi F\|_2^2
		=\sum_{j=1}^3\|x_jh\|_2^2=\|rh\|_2^2.
		\]
		
		Since $\Div h=0$, we have $\xi\cdot F=0$ in the sense of
		distributions. Therefore we can apply Lemma~\ref{lem:transverse} to
		$F$, and we obtain
		\[
		\left\|\frac{F}{|\xi|}\right\|_2
		\leq\frac{2}{3}\|\nabla_\xi F\|_2=\frac{2}{3}\|rh\|_2.
		\]
		This inequality is strict if $h\ne0$, because then $F\ne0$.
		
		We define $A$ by $\widehat A=\frac{i\xi\times F}{|\xi|^2}$ for
		$\xi\ne0$. Since the real and imaginary parts of $F$ are orthogonal to
		$\xi$, we have $|\widehat A|=\frac{|F|}{|\xi|}$. By
		Plancherel's theorem, $A\in L^2$ and $A$ satisfies the
		required estimate. The identities
		\[
		\xi\cdot\widehat A=0,\qquad
		i\xi\times\widehat A
		=-\frac{\xi(\xi\cdot F)-|\xi|^2F}{|\xi|^2}=F
		\]
		imply that $\Div A=0$ and $\nabla\times A=h$. Since $h$ is real, we
		have $F(-\xi)=\overline{F(\xi)}$, hence
		$\widehat A(-\xi)=\overline{\widehat A(\xi)}$, and so $A$ is real. As
		for the
		uniqueness, the difference of two such potentials has zero curl and
		zero divergence, so for almost every $\xi\ne0$ its Fourier transform
		is both parallel and orthogonal to $\xi$. Therefore this difference
		vanishes.
	\end{proof}
	
	\begin{proof}[Proof of Theorem~\ref{thm:main}]
		Let $v\in H_{\mathrm{curl}}$ satisfy $\Div\bigl(\frac{v}{r^2}\bigr)=0$. For
		$h=\frac{v}{r^2}$ we have $\|rh\|_2=\|v\|_H$. Lemma~\ref{lem:potential}
		therefore provides a vector potential $A$ for $h$ with
		$\|A\|_2\leq\frac{2}{3}\|v\|_H$. To estimate $\|v\|_H$, we transfer the
		curl from $A$ to $v$ by integration by parts. Since $v$ is not a test field,
		this step requires an approximation argument.
		
		By Lemma~\ref{lem:approximation}, there are test fields $v_k$ such
		that $v_k\to v$ in $H_{\mathrm{curl}}$. For each $k$,
		the identity $\nabla\times A=h$, which holds in the sense of
		distributions, shows that
		$\int v_k\cdot h\,dx=\int(\nabla\times v_k)\cdot A\,dx$.
		If we replace $v_k$ by $v$ on both sides of this identity, then the
		errors are bounded, respectively, by
		\[
		\|v_k-v\|_H\|rh\|_2,\qquad
		\|\nabla\times(v_k-v)\|_2\|A\|_2.
		\]
		Both tend to zero. Since $h=\frac{v}{r^2}$, we obtain
		\[
		\|v\|_H^2
		=\int_{\R^3}v\cdot h\,dx
		=\int_{\R^3}(\nabla\times v)\cdot A\,dx
		\leq\|\nabla\times v\|_2\|A\|_2.
		\]
		For $v\ne0$ the left-hand side is positive, so $\|\nabla\times v\|_2>0$.
		The strict bound on $\|A\|_2$ then implies
		$\|v\|_H<\frac{2}{3}\|\nabla\times v\|_2$. Squaring this inequality, we deduce
		\eqref{eq:main-v}, with equality only for $v=0$.
		
		For $u\in H_{\mathrm{curl}}$, we apply \eqref{eq:main-v} to
		$v=P_{\Gcal^\perp}u$ and obtain \eqref{eq:main} by Proposition~\ref{prop:projection}.
		Equality forces $v=0$ and hence $\nabla\times u=0$. Conversely, if
		$\nabla\times u=0$, then $\Dcal(u)=0$ by \eqref{eq:main}, so equality holds.
		
		It remains to show that the constant $\frac{9}{4}$ is optimal. To this
		end we use the sequence of toroidal fields from
		\cite[Section~4.4]{Hamamoto2024}. Let $\Theta(x)=e_3\times x$, and
		let $\zeta\in\mathcal C_c^\infty(\R)$ be a real function, $\zeta\ne0$.
		We set
		\begin{equation}\label{eq:sequence}
			u_\varepsilon(x)=m_\varepsilon(r)\Theta(x),\qquad
			m_\varepsilon(r)=r^{-\frac{3}{2}}\zeta(\varepsilon\log r),\qquad\varepsilon>0.
		\end{equation}
		Each $u_\varepsilon$ is smooth and supported in an annulus. Since
		$\Theta$ is tangent to the spheres centered at the origin and $\Div\Theta=0$, both $u_\varepsilon$ and
		$\frac{u_\varepsilon}{r^2}$ are solenoidal. In particular,
		$\Dcal(u_\varepsilon)=\|u_\varepsilon\|_H^2$ and
		$\|\nabla\times u_\varepsilon\|_2=\|\nabla u_\varepsilon\|_2$.
		
		To compute the quotient, we write $m=m_\varepsilon$. Each
		component of $\Theta$ is linear, hence harmonic. Therefore, expanding the
		square and integrating by parts, we get
		\[
		\int_{\R^3}|\nabla(m\Theta)|^2\,dx
		=\int_{\R^3}|\Theta|^2|\nabla m|^2\,dx
		+\sum_{i=1}^3\int_{\R^3}\nabla\Theta_i\cdot\nabla(m^2\Theta_i)\,dx
		=\int_{\R^3}|\Theta|^2|\nabla m|^2\,dx.
		\]
		Since $\Theta(r\omega)=r(e_3\times\omega)$, the angular factor
		$\int_{\mathbb S^2}|e_3\times\omega|^2\,d\omega$ cancels in the quotient,
		which is therefore equal to $\int_0^\infty r^4|m'|^2\,dr$ divided by
		$\int_0^\infty r^2m^2\,dr$. In view of \eqref{eq:sequence}, the
		substitution $s=\varepsilon\log r$ gives
		\begin{equation}\label{eq:sharp-quotient}
			\frac{\|\nabla\times u_\varepsilon\|_2^2}{\Dcal(u_\varepsilon)}
			=\frac{\int_{\R}|\varepsilon\zeta'-\frac{3}{2}\zeta|^2\,ds}
			{\int_{\R}\zeta^2\,ds}
			=\frac{9}{4}+\varepsilon^2\frac{\int_{\R}|\zeta'|^2\,ds}
			{\int_{\R}\zeta^2\,ds}
			\to\frac{9}{4}.
		\end{equation}
		Here the integral of the mixed term vanishes, because $\zeta$ has
		compact support. Letting $\varepsilon\to0$, we see that the constant
		$\frac{9}{4}$ is optimal in \eqref{eq:main} and in \eqref{eq:main-v}.
	\end{proof}
	
	\section{Comparison with the Hardy--Leray inequality}\label{sec:comparison}
	
	\begin{proof}[Proof of Theorem~\ref{prop:comparison}]
		\emph{The upper bound and its equality case.}
		Let $u\in H$ satisfy $\Div u=0$ in the sense of distributions and
		put $g=P_{\Gcal}u$. By orthogonality,
		\[
		\Dcal(u)=\|u\|_H^2-\|g\|_H^2,\qquad
		\langle u,g\rangle_H=\|g\|_H^2.
		\]
		Thus $\Dcal(u)\leq\|u\|_H^2$, and by Proposition~\ref{prop:projection}
		equality holds if and only if $\Div\bigl(\frac{u}{r^2}\bigr)=0$.
		On $\R^3\setminus\{0\}$, the product rule \eqref{eq:div-identity} shows that
		$\Div\bigl(\frac{u}{r^2}\bigr)=-\frac{2x\cdot u}{r^4}$.
		Hence, if equality holds, then $x\cdot u=0$ almost everywhere.
		Conversely, suppose that $x\cdot u=0$. Let $\eta_\delta$ be a smooth
		radial cutoff function such that $\eta_\delta=0$ on $B_\delta$,
		$\eta_\delta=1$ outside $B_{2\delta}$, $0\leq\eta_\delta\leq1$ and
		$|\nabla\eta_\delta|\leq\frac{C}{\delta}$. Since
		$u\cdot\nabla\eta_\delta=0$, we have, for every scalar test function
		$\phi$,
		\[
		\int_{\R^3}\eta_\delta\,\frac{u}{r^2}\cdot\nabla\phi\,dx
		=\int_{\R^3}\frac{u}{r^2}\cdot\nabla(\eta_\delta\phi)\,dx=0.
		\]
		As $\frac{u}{r^2}\in L^1_{\mathrm{loc}}$, we may let $\delta\to0$ and obtain
		$\Div\bigl(\frac{u}{r^2}\bigr)=0$ in $\R^3$.
		Thus equality holds if and only if $u$ is toroidal. In particular, it
		holds for the fields given by \eqref{eq:sequence}, so the constant in
		the second inequality in \eqref{eq:distance-comparison} is optimal.
		
		\emph{An estimate on test gradients.}
		For the proof of the lower bound we assume that $u\ne0$. Given
		$\phi\in\mathcal C_c^\infty(\R^3)$, let $\bar\phi(r)$ denote its
		spherical mean and let $\phi_0=\phi-\bar\phi$. Both functions are
		smooth and compactly supported, since $\bar\phi$ is the average of
		$\phi$ over all rotations.
		Since $\Div u=0$, the flux
		of $u$ through almost every sphere centered at the origin is zero. Indeed, for
		$\beta\in\mathcal C_c^\infty((0,\infty))$ the function
		$x\mapsto\int_{|x|}^\infty\beta(s)\,ds$ is smooth, compactly supported,
		and constant near the origin. Testing $\Div u=0$ against
		this function, we find
		\[
		\int_0^\infty \beta(r)r^2
		\int_{\mathbb S^2}u(r\omega)\cdot\omega\,d\omega\,dr=0.
		\]
		The spherical mean of $\partial_r\phi_0$ also vanishes.
		Integrating in $r$ against $\bar\phi'(r)$, we get
		$\langle u,\nabla\bar\phi\rangle_H
		=\langle\nabla\phi_0,\nabla\bar\phi\rangle_H=0$. Consequently,
		\[
		\langle u,\nabla\phi\rangle_H=\langle u,\nabla\phi_0\rangle_H,
		\qquad \|\nabla\phi_0\|_H\leq\|\nabla\phi\|_H.
		\]
		
		Let $f=\frac{\phi_0}{r}$. Since $\phi_0(0)=0$, we have $f=O(1)$ and
		$\nabla f=O(r^{-1})$ near the origin. Thus $f\in H^1(\R^3)$, and the
		spherical means of $f$ vanish. We shall use the identity
		$2\int_{\R^3}\frac{f\,\partial_r f}{r}\,dx=-\left\|\frac{f}{r}\right\|_2^2$,
		which follows by integration by parts. Indeed,
		$\Div\bigl(\frac{x}{r^2}\bigr)=\frac{1}{r^2}$ away from the origin, and the boundary
		term on $\partial B_\delta$ is bounded by
		$\delta^{-1}\int_{\partial B_\delta}f^2\,dS=O(\delta)$.
		Since $f$ has zero mean on each sphere, we may apply the Poincar\'e inequality
		on $\mathbb S^2$ with first positive eigenvalue $2$. Integrating in $r$
		and using the preceding integration by parts gives
		\begin{equation}\label{eq:potential-Hardy}
			\|\nabla f\|_2^2\geq\|\partial_r f\|_2^2+2\left\|\frac{f}{r}\right\|_2^2
			=\left\|\partial_r f+\frac{f}{2r}\right\|_2^2+\frac{9}{4}\left\|\frac{f}{r}\right\|_2^2.
		\end{equation}
		For this form of the Hardy inequality with remainder, see Bez, Machihara
		and Ozawa \cite{BezMachiharaOzawa2020}.
		
		In order to estimate $\langle u,\nabla\phi_0\rangle_H$, we replace
		$\nabla\phi_0$ by a field which has a smaller norm in $H$ and the same
		inner product with $u$.
		Since $\Div u=0$, we may subtract $r^2\nabla\chi$ for any scalar
		test function $\chi$
		without changing this inner product. For
		the choice $\chi=\frac{\phi_0}{r^2}$, we have the identities
		\[
		\nabla\phi_0=r\nabla f+fn,\qquad
		r^2\nabla\Bigl(\frac{\phi_0}{r^2}\Bigr)=r\nabla f-fn .
		\]
		This choice is admissible, even though $\chi$ may be singular at the origin.
		Indeed, $\chi=O(r^{-1})$ and $\nabla\chi=O(r^{-2})$ there. With the
		cutoff $\eta_\delta$ above, these bounds imply
		$\|r\nabla(\chi-\eta_\delta \chi)\|_2=O(\delta^{\frac{1}{2}})$.
		Testing with $\eta_\delta \chi$ and using $\frac{u}{r}\in L^2$, we conclude in the limit that
		$\int_{\R^3}u\cdot\nabla\chi\,dx=0$.
		For $t\geq0$ let $V_t=\nabla\phi_0-tr^2\nabla\chi$. Then
		$\langle u,V_t\rangle_H=\langle u,\nabla\phi\rangle_H$.
		Since $\frac{V_t}{r}=(1-t)\nabla f+(1+t)\frac{fn}{r}$, expanding the
		square and using the above integration by parts we get
		\begin{equation}\label{eq:Rt-norm}
			\|V_t\|_H^2=(1-t)^2\|\nabla f\|_2^2+2t(1+t)\left\|\frac{f}{r}\right\|_2^2.
		\end{equation}
		For $t=0$ this identity reads $\|\nabla f\|_2=\|\nabla\phi_0\|_H$.
		If we estimate $\left\|\frac{f}{r}\right\|_2^2$ in \eqref{eq:Rt-norm} by
		means of \eqref{eq:potential-Hardy}, then we obtain the coefficient
		\[
		(1-t)^2+\frac{8}{9}t(1+t)
		=1-\frac{10}{9}t+\frac{17}{9}t^2
		\]
		in front of $\|\nabla f\|_2^2$. It attains its minimum
		$\frac{128}{153}$ at $t_0=\frac{5}{17}$. Keeping also the remainder term
		from \eqref{eq:potential-Hardy} and applying
		the Cauchy--Schwarz inequality
		to $\langle u,V_{t_0}\rangle_H$, we obtain
		\begin{equation}\label{eq:pairing-remainder}
			\frac{|\langle u,\nabla\phi\rangle_H|^2}{\|u\|_H^2}
			+\kappa\left\|\partial_r f+\frac{f}{2r}\right\|_2^2
			\leq\frac{128}{153}\|\nabla f\|_2^2,
			\qquad \kappa=\frac{8}{9}t_0(1+t_0)>0.
		\end{equation}
		
	\emph{Passage to the projection and the strict inequality.}
		Let $\phi_j$ be test functions such that $\nabla\phi_j\to g$ in $H$,
		and let $f_j=\frac{\phi_j-\bar\phi_j}{r}$. Since we want to exclude
		equality, we have to pass to the limit in
		\eqref{eq:pairing-remainder} together with the remainder term.
		Applying the preceding inequalities to
		$\phi_j-\phi_k$, we find
		\[
		\frac{3}{2}\left\|\frac{f_j-f_k}{r}\right\|_2\leq\|\nabla(f_j-f_k)\|_2
		\leq\|\nabla(\phi_j-\phi_k)\|_H\to0.
		\]
		Also,
		$\|f_j-f_k\|_{L^2(B_R)}\leq R\left\|\frac{f_j-f_k}{r}\right\|_2$ for
		every $R>0$. Hence $f_j\to f$ in $H^1_{\mathrm{loc}}$ for some $f$, and
		$\nabla f_j\to\nabla f$, $\frac{f_j}{r}\to\frac{f}{r}$ in $L^2(\R^3)$.
		Consequently, $\partial_r f_j+\frac{f_j}{2r}$ converges in $L^2$ to
		$\partial_r f+\frac{f}{2r}$. Since
		$\|\nabla f_j\|_2\leq\|\nabla\phi_j\|_H$, we also have
		$\|\nabla f\|_2\leq\|g\|_H$. Passing to the limit, we see that
		\eqref{eq:pairing-remainder} implies
		\[
		\frac{\|g\|_H^4}{\|u\|_H^2}
		+\kappa\left\|\partial_r f+\frac{f}{2r}\right\|_2^2
		\leq\frac{128}{153}\|\nabla f\|_2^2
		\leq\frac{128}{153}\|g\|_H^2.
		\]
		
		If $g=0$, then $\Dcal(u)=\|u\|_H^2$ and the first inequality in
		\eqref{eq:distance-comparison} is strict, because $u\ne0$. Suppose that
		$g\ne0$. Then the last inequality implies
		$\|g\|_H^2\leq\frac{128}{153}\|u\|_H^2$. If equality held here, then
		the first term on the left-hand side would be equal to the right-hand
		side, and since $\kappa>0$, we would get
		\[
		\partial_r f+\frac{f}{2r}=0\quad\text{a.e.},\qquad
		\|\nabla f\|_2=\|g\|_H>0.
		\]
		As in the proof of Lemma~\ref{lem:transverse}, $f$ is locally
		absolutely continuous on almost every ray, and hence
		$f(r\omega)=r^{-\frac{1}{2}}b(\omega)$. For $R>1$ we have
		\[
		(\log R)\int_{\mathbb S^2}|b|^2\,d\omega
		=\int_1^R\int_{\mathbb S^2}|f(r\omega)|^2\,d\omega\,dr
		\leq\left\|\frac{f}{r}\right\|_2^2.
		\]
		Letting $R\to\infty$, we conclude that $b=0$, which contradicts
		$\|\nabla f\|_2>0$. Thus $\|g\|_H^2<\frac{128}{153}\|u\|_H^2$,
		and since $\Dcal(u)=\|u\|_H^2-\|g\|_H^2$, the first inequality in
		\eqref{eq:distance-comparison} is strict.
		
		It remains to note that the constant $\frac{25}{153}$ is optimal, which
		follows from \eqref{eq:common-limits} below.
	\end{proof}
	
	We close this section with a lemma which is used in Sections~\ref{sec:joint}
	and~\ref{sec:sharpness}.
	
	\begin{lemma}\label{lem:div-curl}
		If $u\in H_{\mathrm{curl}}$ and $\Div u=0$, then
		\begin{equation}\label{eq:div-curl-solenoidal}
			\nabla u\in L^2,\qquad \|\nabla u\|_2=\|\nabla\times u\|_2 .
		\end{equation}
	\end{lemma}
	
	\begin{proof}
		Let $\theta_R(x)=\theta\bigl(\frac{x}{R}\bigr)$ be a smooth cutoff function
		equal to one on $B_R$ and to zero outside $B_{2R}$, and let
		$v_R=\theta_Ru$. Then $v_R\in L^2$. Since
		$|\nabla\theta_R|\leq\frac{C}{r}$ and $\nabla\theta_R$ vanishes outside the
		set $\{R\leq r\leq2R\}$, we have
		$\big\||\nabla\theta_R|\,|u|\big\|_2\leq C\left\|\frac{u}{r}\right\|_{L^2(\{R<r<2R\})}\to0$
		as $R\to\infty$. By the product rule, $\Div v_R\to0$ and
		$\nabla\times v_R\to\nabla\times u$ in $L^2$.
		For any $v\in L^2$ with curl and divergence in $L^2$,
		Plancherel's theorem and
		$|\xi|^2|\widehat v|^2=|\xi\times\widehat v|^2+|\xi\cdot\widehat v|^2$
		give $\|\nabla v\|_2^2=\|\nabla\times v\|_2^2+\|\Div v\|_2^2$.
		Applying this identity to
		$v_R-v_S$, we see that $(\nabla v_R)$ satisfies the
		Cauchy condition in $L^2$ as $R\to\infty$. Since $v_R\to u$ in
		$L^2_{\mathrm{loc}}$, its limit is $\nabla u$, and
		\eqref{eq:div-curl-solenoidal} follows by letting $R\to\infty$.
	\end{proof}
	
	\section{The Hardy--Leray inequality with two remainder terms}\label{sec:joint}
	
	\begin{proof}[Proof of Theorem~\ref{thm:joint}: sufficiency]
		Let $u\in H_{\mathrm{curl}}$ be solenoidal. We set $t=\log r$ and
		$U(t,\omega)=r^{\frac{1}{2}}u(r\omega)$. Then $\|u\|_H^2$ and
		$R_{\mathrm{rad}}(u)$ are the squares of the norms of $U$ and
		$\partial_tU$ in $L^2(\R\times\mathbb S^2,dt\,d\omega)$, respectively.
		By Lemma~\ref{lem:div-curl}, we have $\nabla u\in L^2$, and hence
		$U\in H^1(\R\times\mathbb S^2)$. As in
		\cite[Sections~3--4]{Hamamoto2024}, we expand $U$ in vector spherical
		harmonics and take the unitary Fourier transform with respect to $t$,
		so that $\partial_t$ corresponds to the multiplication by $i\xi$.
		
		\emph{The contribution of one spherical harmonic.}
		Let $Y$ be a normalized spherical harmonic of degree $\ell\ge1$, let
		$\lambda=\ell(\ell+1)$, and let $\nabla_S$ denote the gradient on
		$\mathbb S^2$. By the vector spherical harmonic expansion
		\cite[Corollary~2.47]{KirschHettlich2015}, the contribution of $Y$ to
		$\widehat U(\xi,\cdot)$ is
		\[
		aY\omega+b\nabla_SY+c\,\omega\times\nabla_SY,
		\]
		where the coefficients $a$, $b$ and $c$ depend on $\xi$. The first two
		terms form the poloidal part, and the third one is the toroidal part.
		The condition $\Div u=0$ means that
		$\lambda b=\bigl(i\xi+\frac{3}{2}\bigr)a$. For $\ell=0$ it reads
		$\bigl(i\xi+\frac{3}{2}\bigr)a=0$, hence $a=0$ and the harmonics of
		degree zero do not appear. The radial part of a test potential can be omitted in
		$\Dcal(u)$ since its gradient is $H$-orthogonal to $u$ and to the gradient of the
		mean-zero part, as shown in Section~\ref{sec:comparison}.
		
		We begin with the poloidal part. By Plancherel's theorem, its
		contribution to $\|u\|_H^2$ is the integral of $m=|a|^2+\lambda|b|^2$
		with respect to $\xi$. We call $m$ the density of $\|u\|_H^2$, and we
		use the same terminology for the other quadratic forms. If
		$\psi=r^{\frac{1}{2}}h(t)Y(\omega)$, then the coefficients of
		$r^{\frac{1}{2}}\nabla\psi$ are
		$\bigl(\bigl(i\xi+\frac{1}{2}\bigr)\widehat h,\widehat h\bigr)$, and the
		density of $\|\nabla\psi\|_H^2$ is $A|\widehat h|^2$, where
		$A=\lambda+z+\frac{1}{4}$ and $z=\xi^2$. Therefore the density of
		$\Dcal(u)$ is the minimum with respect to $\widehat h$ of the density of
		$\|u-\nabla\psi\|_H^2$. In view of the relation between $a$ and $b$,
		this minimum is equal to
		\[
		d=m-\frac{\bigl|\bigl(\frac{1}{2}-i\xi\bigr)a+\lambda b\bigr|^2}{A}
		=m-\frac{4|a|^2}{A},
		\]
		and the minimizer is $\widehat h=2a/A$. Since $A|\widehat h|^2=4|a|^2/A\le m$,
		each $h$ belongs to $H^1(\R)$ and, by Parseval's identity, the sum of the
		minimizing gradients converges in $H$. Approximating each $h$ in $H^1(\R)$ by
		smooth compactly supported functions thus gives finite sums of test gradients
		supported in annuli that converge to $P_{\Gcal}u$ in $H$.
		
		The density of $\|\nabla\times u\|_2^2$ for the poloidal part is
		$e=\lambda\bigl|\bigl(i\xi+\frac{1}{2}\bigr)b-a\bigr|^2$, and a direct
		computation shows that $e=Ad$. Since $m=\frac{(A+2)|a|^2}{\lambda}$,
		wherever $m>0$ we obtain
		\begin{equation}\label{eq:modal-joint}
			q=\frac{d}{m}=1-\frac{4\lambda}{A(A+2)},\qquad
			p=\frac{e}{m}=Aq .
		\end{equation}
		For the toroidal part, every gradient is orthogonal to
		$c\,\omega\times\nabla_SY$, and so $d=m=\lambda|c|^2$. The radial and the
		tangential components of the curl give the density
		$\lambda^2|c|^2+\lambda\bigl|i\xi+\frac{1}{2}\bigr|^2|c|^2=Am$. Thus
		$q=1$ and $p=Aq$ also in this case. In both cases the density of
		$R_{\mathrm{rad}}(u)$ is $zm$. In view of
		Lemma~\ref{lem:div-curl}, $\|\nabla u\|_2^2$ is obtained by
		integrating the densities of $\|\nabla\times u\|_2^2$ with respect to
		$\xi$ and summing over all the harmonics.
		
		\emph{The two vertices.}
		Let $q_0=\frac{25}{153}$, so that $\frac{9}{4}q_0=\frac{25}{68}$. In the
		poloidal case, $q$ is increasing in $z$, and for $z=0$ it is
		increasing in $\lambda\ge2$, because
		\[
		\frac{\bigl(\lambda+\frac{1}{4}\bigr)\bigl(\lambda+\frac{9}{4}\bigr)}{\lambda}
		=\lambda+\frac{5}{2}+\frac{9}{16\lambda}
		\]
		is increasing there. Hence $q\ge q_0$, since $q_0$ is the value of $q$
		for $\lambda=2$ and $z=0$. Recalling that $q=1$ in the toroidal case, in
		both cases we get
		\[
		p-\frac{9}{4}q=(\lambda-2+z)q\ge q_0 z .
		\]
		Since $\frac{25}{68}=\frac{9}{4}q_0$, the density of
		\[
		\|\nabla u\|_2^2-\frac{25}{68}\|u\|_H^2
		-q_0R_{\mathrm{rad}}(u)-R_{\mathrm{dist}}(u)
		\]
		is $\bigl(p-\frac{9}{4}q-q_0z\bigr)m\ge0$. Integrating with respect to
		$\xi$ and summing over the harmonics, we obtain \eqref{eq:joint} with
		$(\alpha,\beta)=(q_0,1)$.
		
		Now let $(\alpha,\beta)=\bigl(1,\frac{9}{26}\bigr)$. Here the essential
		case is the poloidal part with $\lambda=2$. For $\lambda=2$ and $z>0$,
		we infer from \eqref{eq:modal-joint} that
		\[
		\frac{p-z-\frac{25}{68}}{\frac{9}{4}(q-q_0)}
		=\frac{4z+9}{4z+26}\ge\frac{9}{26},
		\]
		whereas for $z=0$ we have $p=\frac{25}{68}$ and $q=q_0$. If
		$\lambda\ge6$, then in the poloidal case
		\[
		p-z=\lambda+\frac{1}{4}-\frac{4\lambda}{A+2}\ge\frac{9}{4},
		\]
		and in the toroidal case $p-z=\lambda+\frac{1}{4}\ge\frac{9}{4}$ for
		every $\lambda\ge2$. Since $q\le1$, in these two cases we have
		$p-z\ge\frac{9}{4}q=\frac{25}{68}+\frac{9}{4}(q-q_0)$, that is, both
		remainders can be taken with coefficient $1$. Therefore
		\[
		p-z-\frac{25}{68}\ge\frac{9}{26}\cdot\frac{9}{4}(q-q_0)
		\]
		in all cases, and integrating and summing as above we obtain
		\eqref{eq:joint} with $(\alpha,\beta)=\bigl(1,\frac{9}{26}\bigr)$.
		
		Finally, the right-hand side of \eqref{eq:joint} is affine in
		$(\alpha,\beta)$, so \eqref{eq:joint} holds also on the segment joining
		$(q_0,1)$ and $\bigl(1,\frac{9}{26}\bigr)$. Since
		$R_{\mathrm{rad}}(u)\ge0$ and $R_{\mathrm{dist}}(u)\ge0$, each of the
		coefficients $\alpha$ and $\beta$ may be decreased, and thus
		\eqref{eq:joint} holds for all $(\alpha,\beta)$ from the polygon.
	\end{proof}
	
	For the poloidal--toroidal decomposition $u=u_P+u_T$, the proof shows that
	the full radial remainder can be retained together with $\frac{9}{26}R_{\mathrm{dist}}(u_P)+R_{\mathrm{dist}}(u_T)$,
	with the toroidal contribution as in \cite[(4.27)]{Hamamoto2024}.
	
	\section{Sharpness and symmetry}\label{sec:sharpness}
	
	\begin{proof}[Proof of Theorem~\ref{thm:joint}: necessity]
		For the toroidal fields $u_\varepsilon$ in \eqref{eq:sequence},
		$r^{1/2}u_\varepsilon(r\omega)=\zeta(\varepsilon\log r)(e_3\times\omega)$.
		Thus \eqref{eq:sharp-quotient} and the definition of $R_{\mathrm{rad}}$
		reduce \eqref{eq:joint} to
		\[
		(1-\alpha)\varepsilon^2\frac{\|\zeta'\|_2^2}{\|\zeta\|_2^2}
		+(1-\beta)\frac{32}{17}\ge0 .
		\]
		Letting $\varepsilon\to\infty$ and $\varepsilon\to0$, respectively, we get 
		$\alpha\le1$ and $\beta\le1$.
		
		We keep the notation $U$, $z$ and $q_0$ from Section~\ref{sec:joint}.
		Fix a real normalized spherical harmonic $Y$ of degree one and a nonzero
		real function $\eta\in\mathcal C_c^\infty(\R)$.
		To obtain the remaining condition, for $L>1$ we consider the
		poloidal field $u_L$ for which
		$U(t,\omega)=a_L(t)Y\omega+b_L(t)\nabla_S Y$, where
		\[
		a_L(t)=\eta(t/L),\qquad
		b_L(t)=\frac{1}{2}\Bigl(a_L'(t)+\frac{3}{2}a_L(t)\Bigr).
		\]
		Again, $u_L$ is a solenoidal test field supported in an annulus. The
		densities of $\|u_L\|_H^2$ and $R_{\mathrm{dist}}(u_L)$ are
		$M(z)|\widehat a_L|^2$ and $W(z)|\widehat a_L|^2$, respectively, where
		\[
		M(z)=\frac{1}{2}\Bigl(z+\frac{17}{4}\Bigr),\qquad
		W(z)=\frac{9}{4}(q-q_0)M(z)
		=\frac{16}{17}\,\frac{z\bigl(z+\frac{13}{2}\bigr)}{z+\frac{9}{4}}.
		\]
		Let $F(z)=\frac{4z+9}{4z+26}$. By the computations in
		Section~\ref{sec:joint}, the density of
		$\|\nabla u_L\|_2^2-\frac{25}{68}\|u_L\|_H^2-\alpha R_{\mathrm{rad}}(u_L)$
		is $\bigl[F(z)W(z)+(1-\alpha)zM(z)\bigr]|\widehat a_L|^2$. Since
		$\widehat a_L(\xi)=L\widehat\eta(L\xi)$, the substitution $s=L\xi$
		yields
		\[
		\lim_{L\to\infty}
		\frac{\|\nabla u_L\|_2^2-\frac{25}{68}\|u_L\|_H^2-\alpha R_{\mathrm{rad}}(u_L)}
		{R_{\mathrm{dist}}(u_L)}
		=\frac{9}{26}+(1-\alpha)\frac{1-\frac{9}{26}}{1-q_0}.
		\]
		Indeed, $W(z)/z$ extends continuously to $z=0$, where it takes the value
		$W'(0)>0$, and $\frac{M(0)}{W'(0)}=\frac{1-\frac{9}{26}}{1-q_0}$.
		After the common factor $\frac{1}{L}$ is cancelled, the integrands in
		the numerator and in the denominator are bounded by
		$C(s^2+s^4)|\widehat\eta(s)|^2$, so we may use the dominated convergence
		theorem; the denominator tends to $W'(0)\|\eta'\|_2^2>0$.
		Consequently, if \eqref{eq:joint} holds, then $\beta$ cannot exceed the
		above limit, which is an affine function of $\alpha$ equal to $1$ for
		$\alpha=q_0$ and to $\frac{9}{26}$ for $\alpha=1$. Together with the
		conditions $\alpha\le1$ and $\beta\le1$, this shows that
		$(\alpha,\beta)$ belongs to the polygon. Observe that we have used only
		solenoidal test fields.
		
		The same poloidal fields show that the constants in
		\eqref{eq:distance-comparison} and \eqref{eq:HL} are optimal. Indeed, the
		quotients $\Dcal(u_L)/\|u_L\|_H^2$ and $\|\nabla u_L\|_2^2/\|u_L\|_H^2$
		are the averages of $q$ and $p$ with respect to the measure
		$M(z)|\widehat a_L(\xi)|^2\,d\xi$. Substituting $s=L\xi$ and using the
		dominated convergence theorem once more, we see that they tend to the values of $q$ and $p$ for $\lambda=2$ and $z=0$; here we use the estimate $M(z)(1+p(z))\le C(1+z^2)$ and the
		fact that $\widehat\eta$ is rapidly decreasing. Hence
		\begin{equation}\label{eq:common-limits}
			\lim_{L\to\infty}\frac{\Dcal(u_L)}{\|u_L\|_H^2}=\frac{25}{153},
			\qquad
			\lim_{L\to\infty}\frac{\|\nabla u_L\|_2^2}{\|u_L\|_H^2}
			=\frac{9}{4}\cdot\frac{25}{153}=\frac{25}{68}.
		\end{equation}
	\end{proof}
	
	\subsection{Axial symmetry}\label{sec:symmetry}
	
	Let $\cO=SO(2)\times\{1\}$ be the group of rotations about the
	$x_3$-axis, and let
	\[
	H_{\mathrm{curl}}^{\cO}
	\coloneqq\{u\in H_{\mathrm{curl}}:
	u(Qx)=Qu(x)\text{ for a.e. }x,\ \text{for every }Q\in\cO\}.
	\]
	For $x=(\rho\cos\theta,\rho\sin\theta,x_3)$ with $\rho>0$, let
	$e_\rho=(\cos\theta,\sin\theta,0)$, $e_\theta=(-\sin\theta,\cos\theta,0)$
	and $e_3=(0,0,1)$. We define the classes of axisymmetric poloidal and
	toroidal fields by
	\[
	\begin{aligned}
		H_{\mathrm{curl}}^{\cS}&\coloneqq\{u\in H_{\mathrm{curl}}^{\cO}:
		u=u_\rho(\rho,x_3)e_\rho+u_3(\rho,x_3)e_3\},\\
		H_{\mathrm{curl}}^{\cT}&\coloneqq\{u\in H_{\mathrm{curl}}^{\cO}:
		u=u_\theta(\rho,x_3)e_\theta\},
	\end{aligned}
	\]
	respectively, where the equalities are understood almost everywhere.
	Note that no condition on the divergence is imposed in the poloidal
	class. On the other hand, each field $u\in H_{\mathrm{curl}}^{\cT}$ is
	tangent to the spheres centered at the origin and solenoidal, which is
	seen by integrating $u\cdot\nabla\phi$ with respect to $\theta$ for a
	test function $\phi$. If $\mathcal X$ is one of the classes $\cO$,
	$\cS$ or $\cT$, we set
	\[
	C_{\mathcal X}\coloneqq\inf_{\substack{u\in H_{\mathrm{curl}}^{\mathcal X}\\ \Dcal(u)>0}}
	\frac{\|\nabla\times u\|_2^2}{\Dcal(u)} .
	\]
	
	\begin{corollary}\label{cor:symmetry}
		We have $C_{\cO}=C_{\cS}=C_{\cT}=\frac{9}{4}$, and none of these three
		infima is attained. Moreover, none of them changes if it is taken only
		over the solenoidal test fields from the corresponding class.
	\end{corollary}
	
	\begin{proof}
		If $\Dcal(u)>0$, then $\nabla\times u\ne0$ and, by
		Theorem~\ref{thm:main}, $\|\nabla\times u\|_2^2>\frac{9}{4}\Dcal(u)$.
		Hence $C_{\mathcal X}\geq\frac{9}{4}$ in each of the three classes.
		The test fields $u_\varepsilon$ given by \eqref{eq:sequence} are
		solenoidal and belong to $H_{\mathrm{curl}}^{\cT}$, because
		$e_3\times x=\rho e_\theta$, and by \eqref{eq:sharp-quotient} the
		corresponding quotients tend to $\frac{9}{4}$.
		
		In the poloidal class we take the fields $u_L$ from the proof of
		Theorem~\ref{thm:joint} with $Y(\omega)=\sqrt{3/(4\pi)}\,\omega_3$. Since
		$\nabla_S\omega_3=e_3-\omega_3\omega$, both $Y\omega$ and $\nabla_S Y$
		have only the $e_\rho$ and $e_3$ components, and the coefficients do
		not depend on $\theta$. Thus $u_L$ is a solenoidal test field in
		$H_{\mathrm{curl}}^{\cS}$, and \eqref{eq:common-limits} together with
		Lemma~\ref{lem:div-curl} yields
		\[
		\frac{\|\nabla\times u_L\|_2^2}{\Dcal(u_L)}
		\longrightarrow\frac{25/68}{25/153}=\frac94 .
		\]
		Both sequences consist of solenoidal test fields and belong to
		$H_{\mathrm{curl}}^{\cO}$. Thus $C_{\cO}=C_{\cS}=C_{\cT}=\frac{9}{4}$,
		also when the infima are taken over solenoidal test fields.
		The strict inequality at the start of the proof excludes attainment in each class.
	\end{proof}
	
	For a nonzero $\sigma\in\mathcal C_c^\infty((0,\infty))$, consider the poloidal test field
	\[
	w=r^2\nabla\times\bigl(\sigma(r)(e_3\times x)\bigr),\qquad
	w\cdot\omega=2r^2\sigma(r)\omega_3 .
	\]
	Since $w/r^2$ is a curl, $w$ satisfies the weighted constraint in \eqref{eq:main-v}.
	Its radial component is nonzero wherever $\sigma(r)\omega_3\ne0$, so \eqref{eq:div-identity}
	shows that its divergence is nonzero there as well.
	
	\section{A refined convection estimate for perturbations of a Landau flow}\label{sec:fluids}
	
	For $|c|>1$, let $v_c$ denote the velocity field of the stationary Landau
	solution of the incompressible Navier--Stokes equations in $\R^3$ with
	unit viscosity and symmetry axis $\R e_1$, where $e_1=(1,0,0)$.
	Landau derived this family of solutions in \cite{Landau1944}. \v{S}ver\'ak \cite{Sverak2011} proved that the
	Landau solutions, with arbitrary symmetry axes, are the only nontrivial solutions of the
	stationary Navier--Stokes equations in $\R^3\setminus\{0\}$ which are smooth and homogeneous
	of degree $-1$.
	Writing $x=r\omega$, $r=|x|>0$, and $\mu=\omega\cdot e_1$, we can express
	the component formulas in \cite[(1.4)]{KarchPilarczyk2011} as
	\[
	v_c(r\omega)=\frac{2}{r(c-\mu)}
	\left(e_1+\frac{c\mu-1}{c-\mu}\,\omega\right).
	\]
	This field is homogeneous of degree $-1$ and is driven by the point force
	$b(c)\delta_0 e_1$, where $\delta_0$ is the Dirac mass at the origin
	and $b(c)$ is given in \cite[(1.5)]{KarchPilarczyk2011}.
	If $u$ solves the Navier--Stokes equations with the same force, then
	the perturbation $w=u-v_c$ satisfies
	\begin{equation}\label{eq:landau-perturbation-system}
		\begin{cases}
			\partial_t w-\Delta w+(w\cdot\nabla)w
			+(v_c\cdot\nabla)w+(w\cdot\nabla)v_c+\nabla\pi=0,
			& (t,x)\in(0,\infty)\times\R^3,\\
			\Div w=0,\\
			w(0)=w_0,
		\end{cases}
	\end{equation}
	where $\pi$ denotes the perturbation of the pressure; see
	\cite[(2.1)--(2.3)]{KarchPilarczyk2011}. Let $\dot H^1$ be the completion
	of the space of test fields with respect to the norm $\|\nabla w\|_2$,
	and let
	\[
	L^2_\sigma=\{w\in L^2(\R^3;\R^3):\Div w=0\},
	\qquad
	\dot H^1_\sigma=\{w\in\dot H^1(\R^3;\R^3):\Div w=0\},
	\]
	where the divergence is understood in the sense of distributions.
	We also set $H^1_\sigma=L^2_\sigma\cap\dot H^1_\sigma$.
	
	For smooth and sufficiently decaying solutions, testing \eqref{eq:landau-perturbation-system} with $w$ we obtain the {\em energy identity}
	\[
	\frac{1}{2}\frac{d}{dt}\|w(t)\|_2^2+\|\nabla w(t)\|_2^2+B_c(w(t))=0,
	\qquad
	B_c(w)=\int_{\R^3}(w\cdot\nabla)v_c\cdot w\,dx.
	\]
	Karch and Pilarczyk \cite[(2.4), Lemma~3.1 and Theorems~2.1 and~3.2]{KarchPilarczyk2011}
	proved that $|B_c(w)|\le K(c)\|\nabla w\|_2^2$ on $\dot H^1$. Here $K(c)=12\widetilde K(c)$,
	and $\widetilde K(c)$ denotes the largest of the nine constants $K_{j,k}(c)$ in the bounds
	$|x|^2|\partial_j(v_c)_k(x)|\le K_{j,k}(c)$, $j,k=1,2,3$, established in
	\cite[Lemma~3.1]{KarchPilarczyk2011}.
	For $K(c)<1$, their weak solutions satisfy
	\begin{equation}\label{eq:landau-original-energy}
		\|w(t)\|_2^2
		+2\bigl(1-K(c)\bigr)\int_s^t\|\nabla w(\tau)\|_2^2\,d\tau
		\le\|w(s)\|_2^2
	\end{equation}
	for $s=0$ and for almost every $s>0$, and for all $t\ge s$.
	
	By the classical Hardy inequality \eqref{eq:classical}, we have $\dot H^1_\sigma\subset H_{\mathrm{curl}}$.
	We take $\alpha=1$ in Theorem~\ref{thm:joint}, so that Hamamoto's radial remainder
	is retained in full, and $\beta=\frac{9}{26}$, which is then the largest admissible
	coefficient of $R_{\mathrm{dist}}$.
	Thus
	\begin{equation}\label{eq:landau-joint-form}
		\|w\|_H^2\le\frac{68}{25}
		\Bigl(\|\nabla w\|_2^2-R_{\mathrm{rad}}(w)
		-\frac{9}{26}R_{\mathrm{dist}}(w)\Bigr),
		\qquad w\in\dot H^1_\sigma.
	\end{equation}
	
	\begin{corollary}\label{cor:landau}
		For every $w\in\dot H^1_\sigma$,
		\begin{equation}\label{eq:landau-refined}
			|B_c(w)|\le \frac{17}{25}K(c)
			\Bigl(\|\nabla w\|_2^2-R_{\mathrm{rad}}(w)
			-\frac{9}{26}R_{\mathrm{dist}}(w)\Bigr).
		\end{equation}
		Moreover, with $K_\sigma(c):=\frac{8\sqrt{17}}{5(|c|-1)}$,
		\begin{equation}\label{eq:landau-explicit}
			|B_c(w)|\le K_\sigma(c)
			\Bigl(\|\nabla w\|_2^2-\frac{1}{2}R_{\mathrm{rad}}(w)
			-\frac{9}{52}R_{\mathrm{dist}}(w)\Bigr).
		\end{equation}
	\end{corollary}
	
	\begin{proof}
		By \cite[Lemma~3.1]{KarchPilarczyk2011} and the definition of $\widetilde K(c)$, which
		comes from the proof of \cite[Theorem~3.2]{KarchPilarczyk2011}, we have
		\[
		|B_c(w)|\le \widetilde K(c)
		\int_{\R^3}\frac{\bigl(\sum_{j=1}^3|w_j|\bigr)^2}{|x|^2}\,dx
		\le 3\widetilde K(c)\|w\|_H^2.
		\]
		Since $3\widetilde K(c)\,\frac{68}{25}=\frac{17}{25}K(c)$,
		\eqref{eq:landau-refined} follows from \eqref{eq:landau-joint-form}.
		
		To prove \eqref{eq:landau-explicit}, we first estimate
		$|x|\,|v_c(x)|$. With $\mu=(x/|x|)\cdot e_1$, we have
		\[
		(c-\mu)^2-(c\mu-1)^2=(c^2-1)(1-\mu^2)\ge0,
		\]
		so $|c\mu-1|\le|c-\mu|$. By the formula for $v_c$,
		the triangle inequality and $|c-\mu|\ge|c|-1$, we have
		\[
		|x|\,|v_c(x)|\le\frac{4}{|c|-1}\qquad\text{for all }x\ne0,
		\]
		with equality along the ray $x=r\,\operatorname{sgn}(c)e_1$, $r>0$.
		
		Now let $w$ be a solenoidal test field. Since $v_c$ is singular at the origin, we
		integrate by parts over $\R^3\setminus B_\delta$ and let $\delta\to0$; the boundary
		integral on $\partial B_\delta$ is $O(\delta)$, because $v_c=O(r^{-1})$. Using also
		$\Div w=0$, we get
		\begin{equation}\label{eq:landau-product}
			|B_c(w)|
			=\left|\int_{\R^3}(w\cdot\nabla)w\cdot v_c\,dx\right|
			\le\frac{4}{|c|-1}\|w\|_H\|\nabla w\|_2.
		\end{equation}
		To extend \eqref{eq:landau-product} to $\dot H^1_\sigma$, we note that both its
		sides are continuous on $\dot H^1$ by the derivative bounds on $v_c$ and Hardy's
		inequality. Let $w\in\dot H^1_\sigma$. Its mollifications are smooth and solenoidal,
		and they converge to $w$ in $\dot H^1$. By the density result of
		\cite[Section~1.3, $\gamma=0$]{Hamamoto2024}, each of them can be approximated in
		$\dot H^1$ by solenoidal test fields. Therefore \eqref{eq:landau-product} holds for
		every $w\in\dot H^1_\sigma$.
		
		Finally, we estimate $\|w\|_H$ in \eqref{eq:landau-product} by means of
		\eqref{eq:landau-joint-form}. Since
		$\frac{4}{|c|-1}\cdot\frac{2\sqrt{17}}{5}=K_\sigma(c)$, we get
		\[
		|B_c(w)|\le K_\sigma(c)\,\|\nabla w\|_2
		\Bigl(\|\nabla w\|_2^2-R_{\mathrm{rad}}(w)
		-\frac{9}{26}R_{\mathrm{dist}}(w)\Bigr)^{\frac{1}{2}}.
		\]
		The expression in the parentheses is nonnegative by
		\eqref{eq:landau-joint-form}. Applying the inequality
		$\sqrt{ab}\le\frac{a+b}{2}$ with $a=\|\nabla w\|_2^2$ and with $b$ equal
		to this expression, we obtain \eqref{eq:landau-explicit}.
	\end{proof}
	
	As for coercivity, \eqref{eq:landau-refined} implies that the
	form $\|\nabla w\|_2^2+B_c(w)$ is coercive on $\dot H^1_\sigma$ provided
	that $K(c)<\frac{25}{17}$, which is weaker than the condition $K(c)<1$
	from \cite[(2.5)]{KarchPilarczyk2011}. However, the constant $K(c)$ is
	not given explicitly, and hence neither is the corresponding range of
	$c$. On the other hand, \eqref{eq:landau-explicit} leads to an explicit
	range, since the condition $K_\sigma(c)<1$ is equivalent to
	\begin{equation}\label{eq:landau-threshold}
		|c|>c_\sigma,\qquad c_\sigma=1+\frac{8\sqrt{17}}{5}\approx7.597.
	\end{equation}
	Note that, by \eqref{eq:landau-threshold}, $K_\sigma(c)=\frac{c_\sigma-1}{|c|-1}$.
	In Theorem~\ref{thm:landau-dissipation} below we prove \eqref{eq:landau-original-energy}
	with $K_\sigma(c)$ in place of $K(c)$ and with both remainders from Theorem~\ref{thm:joint}.
	
	\begin{theorem}\label{thm:landau-dissipation}
		Suppose that $|c|>c_\sigma=1+\frac{8\sqrt{17}}{5}$. Then for every $w_0\in L^2_\sigma$ the system
		\eqref{eq:landau-perturbation-system} has a global weak solution $w$,
		in the sense of distributions, such that
		\[
		w\in C_{\mathrm w}([0,\infty);L^2_\sigma)
		\cap L^2_{\mathrm{loc}}([0,\infty);\dot H^1_\sigma),
		\qquad
		\lim_{t\to0^+}\|w(t)-w_0\|_2=0.
		\]
		Moreover,
		\begin{equation}\label{eq:landau-energy-remainder}
			\begin{aligned}
				\|w(t)\|_2^2
				&+2\bigl(1-K_\sigma(c)\bigr)\int_s^t\|\nabla w(\tau)\|_2^2\,d\tau\\
				&+K_\sigma(c)\int_s^t R_{\mathrm{rad}}(w(\tau))\,d\tau
				+\frac{9}{26}K_\sigma(c)\int_s^t R_{\mathrm{dist}}(w(\tau))\,d\tau
				\le\|w(s)\|_2^2
			\end{aligned}
		\end{equation}
		for $s=0$ and for almost every $s>0$, and for all $t\ge s$. Here
		$C_{\mathrm w}([0,\infty);L^2_\sigma)$ stands for the space of weakly
		continuous functions with values in $L^2_\sigma$.
	\end{theorem}
	
	\begin{proof}
		\emph{The regularized problem.}
		Let $\Phi$ be a standard mollifier as in the proof of Lemma~\ref{lem:approximation},
		and let $J_\varepsilon f=\Phi_\varepsilon*f$ for $\varepsilon>0$.
		We regularize
		\eqref{eq:landau-perturbation-system} by mollifying the initial datum and the advecting
		velocity in the quadratic term, that is, we consider
		\begin{equation}\label{eq:landau-regularized}
			\begin{cases}
				\partial_t w_\varepsilon-\Delta w_\varepsilon
				+(J_\varepsilon w_\varepsilon\cdot\nabla)w_\varepsilon
				+(v_c\cdot\nabla)w_\varepsilon+(w_\varepsilon\cdot\nabla)v_c
				+\nabla\pi_\varepsilon=0,\\
				\Div w_\varepsilon=0,\\
				w_\varepsilon(0)=J_\varepsilon w_0.
			\end{cases}
		\end{equation}
		For fixed $\varepsilon$, this problem is solved by the Galerkin method, as in
		\cite[Chapter~III, proof of Theorem~3.1]{Temam1977} and \cite[Theorem~2.1]{KarchPilarczyk2011}. 
		For $a,b\in\R^3$ we denote by $a\otimes b$ the matrix $(a_i b_j)_{i,j=1}^3$.
		Since $|v_c\otimes w|=|v_c||w|$, Hardy's inequality gives $\|v_c\otimes w\|_2\le C_c\|\nabla w\|_2$.
		Moreover, for every $w\in H^1_\sigma$ we have
		\[
		\int_{\R^3}(J_\varepsilon w\cdot\nabla)w\cdot w\,dx=0,\qquad
		\int_{\R^3}(v_c\cdot\nabla)w\cdot w\,dx=0.
		\]
		The first identity holds because $\Div J_\varepsilon w=0$. The second one relies on the fact
		that $\Div v_c=0$ in the sense of distributions in the whole of $\R^3$; indeed, $\Div v_c=0$
		away from the origin and $v_c=O(r^{-1})$. Hence
		$\int_{\R^3}(v_c\cdot\nabla)w\cdot w\,dx=\frac12\int_{\R^3}v_c\cdot\nabla|w|^2\,dx=0$
		for test fields $w$, and the general case follows by density, since the left-hand side is
		continuous on $\dot H^1$ by the bound on $\|v_c\otimes w\|_2$.
		Testing the Galerkin system with the approximate solution and applying these identities and \eqref{eq:landau-explicit}, we obtain energy bounds which are global in time. Hence we can pass to the limit in the Galerkin approximation and recover
		the pressure $\pi_\varepsilon$.
		Taking the divergence of the first equation in \eqref{eq:landau-regularized} and using
		the fact that $w_\varepsilon$, $J_\varepsilon w_\varepsilon$ and $v_c$ are solenoidal, we see that we can take
		\[
		\pi_\varepsilon=\sum_{i,j=1}^3\mathcal R_i\mathcal R_j
		\bigl(w_\varepsilon\otimes J_\varepsilon w_\varepsilon+w_\varepsilon\otimes v_c
		+v_c\otimes w_\varepsilon\bigr)_{ij},
		\]
		where $\mathcal R_1,\mathcal R_2,\mathcal R_3$ denote the Riesz transforms.
		Since $J_\varepsilon w_\varepsilon\in L^\infty(0,T;L^\infty)$ for every $T>0$,
		we have $\pi_\varepsilon\in L^2(0,T;L^2)$, and
		the equation shows that $\partial_t w_\varepsilon\in L^2(0,T;H^{-1})$, where $H^{-1}$ denotes the dual space of $H^1(\R^3;\R^3)$, and so
		we may test \eqref{eq:landau-regularized} with $w_\varepsilon$. By \eqref{eq:landau-explicit},
		the resulting energy identity implies that $w_\varepsilon$ satisfies
		\eqref{eq:landau-energy-remainder} for all $0\le s\le t$.
		
		\emph{Uniform bounds.}
		Since $K_\sigma(c)<1$ and $\|J_\varepsilon w_0\|_2\le\|w_0\|_2$, it follows that the family
		$(w_\varepsilon)$ is bounded in $L^\infty(0,T;L^2)\cap L^2(0,T;H^1)$ for every $T>0$.
		Applying the Leray projection to eliminate the pressure, and using the above bound on
		$\|v_c\otimes w\|_2$ together with $\|J_\varepsilon w_\varepsilon\|_4\le\|w_\varepsilon\|_4$,
		we get
		\[
		\|\partial_t w_\varepsilon\|_{H^{-1}}
		\le C_c\|\nabla w_\varepsilon\|_2+C\|w_\varepsilon\|_4^2
		\le C_c\|\nabla w_\varepsilon\|_2
		+C\|w_\varepsilon\|_2^{1/2}\|\nabla w_\varepsilon\|_2^{3/2}.
		\]
		Hence $(\partial_t w_\varepsilon)$ is bounded in $L^{4/3}(0,T;H^{-1})$.
		
		\emph{Passage to the limit.}
		By the Aubin--Lions lemma applied on balls and a diagonal argument, a subsequence of
		$(w_\varepsilon)$ converges to some $w$ strongly in $L^2((0,T)\times B_R)$ for all $T,R>0$.
		Moreover, the functions $t\mapsto\langle w_\varepsilon(t),\varphi\rangle$ are equicontinuous on
		bounded intervals for every $\varphi\in H^1$. Passing to a further subsequence, we may
		therefore assume that $w\in C_{\mathrm w}([0,\infty);L^2_\sigma)$ and that
		$w_\varepsilon(t)\rightharpoonup w(t)$ weakly in $L^2$ for every $t\ge0$.
		Since $\|J_\varepsilon w_\varepsilon-w_\varepsilon\|_2\le C\varepsilon\|\nabla w_\varepsilon\|_2$
		and $v_c\in L^2_{\mathrm{loc}}$, the matrix fields
		$J_\varepsilon w_\varepsilon\otimes w_\varepsilon$ and $v_c\otimes w_\varepsilon$ converge in
		$L^1_{\mathrm{loc}}$ to $w\otimes w$ and $v_c\otimes w$, respectively. Since all the fields
		involved are solenoidal, the convection terms in \eqref{eq:landau-regularized} are the
		divergences of these matrix fields or of their transposes. Therefore $w$ satisfies
		\eqref{eq:landau-perturbation-system} in the sense of distributions.
		
		\emph{The tail estimate.}
		To control the energy at infinity, we keep the pressure in \eqref{eq:landau-regularized}
		and test this system with $\chi_Rw_\varepsilon$, where $\chi_R$ is a smooth function such
		that $0\le\chi_R\le1$, $\chi_R=0$ on $B_R$, $\chi_R=1$ outside $B_{2R}$ and
		$|\nabla\chi_R|\le C/R$. We claim that
		\[
		\sup_{0\le t\le T}\int_{|x|>2R}|w_\varepsilon(t,x)|^2\,dx
		\le \int_{|x|>R}|J_\varepsilon w_0|^2\,dx+\frac{C_T}{R}
		\qquad(R\ge1),
		\]
		where the constant $C_T$ does not depend on $\varepsilon$ and $R$. Indeed, on
		the support of $\chi_R$ we have $|\nabla v_c|\le C_c/R^2$, and therefore the
		space-time integral of $\chi_R(w_\varepsilon\cdot\nabla)v_c\cdot w_\varepsilon$
		is bounded in absolute value by $C_cTR^{-2}\|w_\varepsilon\|_{L^\infty(0,T;L^2)}^2$.
		Apart from the nonnegative term $\int_{\R^3}\chi_R|\nabla w_\varepsilon|^2\,dx$, which can be
		dropped, all the remaining terms contain $\nabla\chi_R$.
		To estimate those with
		the pressure, we split $\pi_\varepsilon$ into the part generated by the quadratic term
		and the part generated by the two terms containing $v_c$. By the boundedness of the
		Riesz transforms, the former is bounded in $L^{3/2}$ by $C\|w_\varepsilon\|_3^2$, and the
		latter in $L^2$ by $C_c\|\nabla w_\varepsilon\|_2$. In view of the uniform bounds, all the
		terms containing $\nabla\chi_R$ are bounded by $C_T/R$, which proves the claim.
		Combining the tail estimate with the local strong convergence and passing to a further
		subsequence, we find that $w_\varepsilon(s)\to w(s)$ in $L^2$ for almost every
		$s>0$. Moreover, $J_\varepsilon w_0\to w_0$ in $L^2$.
		
		\emph{The energy inequality and the initial datum.}
		By their definitions and Theorem~\ref{prop:comparison}, both remainders are nonnegative
		continuous quadratic forms on $\dot H^1_\sigma$. Hence their time integrals are weakly
		lower semicontinuous in $L^2(s,t;\dot H^1_\sigma)$. We now pass to the limit in
		\eqref{eq:landau-energy-remainder} written for $w_\varepsilon$. On the left-hand side we
		use the weak convergence $w_\varepsilon(t)\rightharpoonup w(t)$ in $L^2$ and the lower
		semicontinuity of the three time integrals, and on the right-hand side the strong
		convergence at time $s$. In this way we obtain \eqref{eq:landau-energy-remainder} for $s=0$, for
		almost every $s>0$, and for all $t\ge s$. Finally, for $s=0$ the inequality
		\eqref{eq:landau-energy-remainder} implies
		$\limsup_{t\to0^+}\|w(t)\|_2\le\|w_0\|_2$, which together with the weak continuity of $w$
		yields $w(t)\to w_0$ in $L^2$ as $t\to0^+$.
	\end{proof}
	
	Let $|c|>c_\sigma$, and let $w$ be a solution given by
	Theorem~\ref{thm:landau-dissipation}. Taking $s=0$ in \eqref{eq:landau-energy-remainder}
	and letting $t\to\infty$, we obtain
	\[
	\int_0^\infty \left(R_{\mathrm{rad}}(w(t))
	+\frac{9}{26}R_{\mathrm{dist}}(w(t))\right)\,dt
	\le \frac{\|w_0\|_2^2}{K_\sigma(c)}.
	\]
	The inequality \eqref{eq:landau-energy-remainder} also bounds the total energy dissipated
	by viscosity, $\int_0^\infty\|\nabla w(\tau)\|_2^2\,d\tau$, by
	$\|w_0\|_2^2/[2(1-K_\sigma(c))]$.
	If $w_0$ is fixed and $|c|$ tends to $c_\sigma$ from above, then
	$K_\sigma(c)=(c_\sigma-1)/(|c|-1)\to1^-$, and so the coefficient $2(1-K_\sigma(c))$
	tends to zero. On the other hand, the upper bound $\|w_0\|_2^2/K_\sigma(c)$ for the two
	remainders tends to $\|w_0\|_2^2$, so both time integrals remain uniformly bounded.
	
	The range $|c|>1$ is natural for Landau fields smooth away from the origin,
	since the denominator $c-\omega\cdot e_1$ is nonzero for every $\omega\in\mathbb S^2$ precisely in this range.
	For each fixed $r>0$, the speed $|v_c(r\,\operatorname{sgn}(c)e_1)|=4/[r(|c|-1)]$
	tends to infinity as $|c|\to1^+$. At each endpoint the limiting profile has one singular
	pole on $\mathbb S^2$ and belongs to the class studied by Li, Li and Yan \cite{LiLiYan2018}.
	By \eqref{eq:landau-threshold}, $K_\sigma(c)$ also tends to infinity in this limit.

	\emph{Open question.} How far can the condition $|c|>c_\sigma$ in
	Theorem~\ref{thm:landau-dissipation} be relaxed while retaining both remainders in
	\eqref{eq:landau-energy-remainder}?
	
	\section*{Statements and Declarations}
	
	\begingroup\small
	\noindent\textbf{Funding.} J.~Mederski was partly supported by the National Science Centre, Poland,
	under the research grant 2023/51/B/ST1/00968.
	This work was completed during R.~Qi's visit to the Institute of Mathematics of the Polish Academy of Sciences.
	R.~Qi was supported by the China Scholarship Council (Grant No.~202506290099).
	
	\smallskip\noindent\textbf{Competing interests.}
	The authors declare that they have no competing interests related to this work.
	
	\smallskip\noindent\textbf{Data availability.}
	No datasets were generated or analysed during this study.
	
	\smallskip\noindent\textbf{Use of artificial intelligence.}
		The authors used ChatGPT by OpenAI and Claude by Anthropic  to assist with the final review of the
	manuscript, including language editing and checks of mathematical arguments
	developed by the authors. The authors take full responsibility for the
	correctness of the mathematical results, the accuracy of the references,
	and the final text.\par
	\endgroup

	\begingroup
	\sloppy
	\raggedright
	\raggedbottom
	
	\endgroup

\begin{thebibliography}{99}
		
		\bibitem{BalinskyEvansLewis2015}
		A.~A.~Balinsky, W.~D.~Evans and R.~T.~Lewis,
		\emph{The Analysis and Geometry of Hardy's Inequality},
		Universitext, Springer, Cham, 2015.
		\url{https://doi.org/10.1007/978-3-319-22870-9}
		
		\bibitem{BezMachiharaOzawa2020}
		N.~Bez, S.~Machihara and T.~Ozawa,
		Hardy type inequalities with spherical derivatives,
		\emph{SN Partial Differ. Equ. Appl.} \textbf{1} (2020), Paper No.~5.
		\url{https://doi.org/10.1007/s42985-019-0001-1}
		
		\bibitem{CostinMazya2008}
		O.~Costin and V.~G.~Maz'ya,
		Sharp Hardy--Leray inequality for axisymmetric divergence-free fields,
		\emph{Calc. Var. Partial Differential Equations} \textbf{32} (2008),
		no.~4, 523--532.
		\url{https://doi.org/10.1007/s00526-007-0151-4}
		
		\bibitem{Hamamoto2020}
		N.~Hamamoto,
		Three-dimensional sharp Hardy--Leray inequality for solenoidal fields,
		\emph{Nonlinear Anal.} \textbf{191} (2020), article~111634.
		\url{https://doi.org/10.1016/j.na.2019.111634}
		
		\bibitem{Hamamoto2024}
		N.~Hamamoto,
		Sharp Hardy--Leray inequality for solenoidal fields,
		\emph{J. Funct. Anal.} \textbf{287} (2024), no.~2, Paper No.~110461, 27~pp.
		\url{https://doi.org/10.1016/j.jfa.2024.110461}
		
		\bibitem{HamamotoTakahashiMA}
		N.~Hamamoto and F.~Takahashi,
		Sharp Hardy--Leray and Rellich--Leray inequalities for curl-free vector fields,
		\emph{Math. Ann.} \textbf{379} (2021), nos.~1--2, 719--742.
		\url{https://doi.org/10.1007/s00208-019-01945-x}
		
		\bibitem{HamamotoTakahashiJFA}
		N.~Hamamoto and F.~Takahashi,
		Sharp Hardy--Leray inequality for curl-free fields with a remainder term,
		\emph{J. Funct. Anal.} \textbf{280} (2021), no.~1, Paper No.~108790.
		\url{https://doi.org/10.1016/j.jfa.2020.108790}
		
		\bibitem{Hardy1925}
		G.~H.~Hardy,
		Notes on some points in the integral calculus. LX. An inequality between integrals,
		\emph{Messenger Math.} \textbf{54} (1925), 150--156.
		
		\bibitem{KarchPilarczyk2011}
		G.~Karch and D.~Pilarczyk,
		Asymptotic stability of Landau solutions to Navier--Stokes system,
		\emph{Arch. Ration. Mech. Anal.} \textbf{202} (2011), 115--131.
		\url{https://doi.org/10.1007/s00205-011-0409-z}
		
		\bibitem{KirschHettlich2015}
		A.~Kirsch and F.~Hettlich,
		\emph{The Mathematical Theory of Time-Harmonic Maxwell's Equations:
			Expansion-, Integral-, and Variational Methods},
		Applied Mathematical Sciences, vol.~190, Springer, Cham, 2015.
		\url{https://doi.org/10.1007/978-3-319-11086-8}
		
		\bibitem{Landau1944}
		L.~D.~Landau,
		A new exact solution of the Navier--Stokes equations,
		\emph{C. R. (Doklady) Acad. Sci. URSS (N.S.)} \textbf{43} (1944), 286--288.
		
		\bibitem{Leray1934}
		J.~Leray,
		Sur le mouvement d'un liquide visqueux emplissant l'espace,
		\emph{Acta Math.} \textbf{63} (1934), 193--248.
		\url{https://doi.org/10.1007/BF02547354}
		
		\bibitem{LiLiYan2018}
		L.~Li, Y.~Y.~Li and X.~Yan,
		Homogeneous solutions of stationary Navier--Stokes equations with isolated
		singularities on the unit sphere. I. One singularity,
		\emph{Arch. Ration. Mech. Anal.} \textbf{227} (2018), no.~3, 1091--1163.
		\url{https://doi.org/10.1007/s00205-017-1181-5}
		
		\bibitem{MederskiSzulkin2021}
		J.~Mederski and A.~Szulkin,
		A Sobolev-type inequality for the curl operator and ground states
		for the curl--curl equation with critical Sobolev exponent,
		\emph{Arch. Ration. Mech. Anal.} \textbf{241} (2021), 1815--1842.
		\url{https://doi.org/10.1007/s00205-021-01684-x}
		
		\bibitem{Sverak2011}
		V.~\v{S}ver\'ak,
		On Landau's solutions of the Navier--Stokes equations,
		\emph{J. Math. Sci. (N.Y.)} \textbf{179} (2011), no.~1, 208--228.
		\url{https://doi.org/10.1007/s10958-011-0590-5}
		
		\bibitem{Temam1977}
		R.~Temam,
		\emph{Navier--Stokes Equations: Theory and Numerical Analysis},
		Studies in Mathematics and its Applications, vol.~2, North-Holland, Amsterdam, 1977.
		\url{https://doi.org/10.1016/S0168-2024(09)X7004-9}
		
	\end{thebibliography}
\end{document}